\documentclass[11pt,a4paper,reqno]{amsart}
\usepackage[T1]{fontenc}
\usepackage{lmodern,amsmath,amssymb}
\usepackage[a4paper,textwidth=153mm,textheight=237mm,headheight=14pt,footskip=26pt,centering]{geometry}
\usepackage{microtype}
\usepackage[hidelinks]{hyperref}
\hypersetup{pdftitle={Superpolynomial Ramsey numbers for linear triple systems of degeneracy two},
  pdfauthor={Meng Ji}}
\newtheorem{theorem}{Theorem}[section]
\newtheorem{lemma}[theorem]{Lemma}
\newtheorem{proposition}[theorem]{Proposition}
\newtheorem{corollary}[theorem]{Corollary}
\newcommand{\Rhat}{\widehat R}
\newcommand{\cD}{\mathcal D}
\newcommand{\cF}{\mathcal F}
\newcommand{\cG}{\mathcal G}
\DeclareMathOperator{\girth}{girth}
\numberwithin{equation}{section}
\title[Ramsey numbers of linear triple systems]{Superpolynomial Ramsey numbers for\\ linear triple systems of degeneracy two}
\author{Meng Ji}
\address{School of Mathematical Sciences and Institute of Mathematics and
  Interdisciplinary Sciences, Tianjin Normal University, Tianjin, China}
\email{mji@tjnu.edu.cn}
\date{}
\begin{document}
\begin{abstract}
Bounded degeneracy does not imply a polynomial bound on the two-color
Ramsey number of a triple system. For every sufficiently large $n$ we
construct a linear triple system $H$ on $n$ vertices of degeneracy
exactly two with $R_3(H)\ge 2^{c(\log n)^{4/3}}$, where $c>0$ is an
absolute constant. Each edge of $H$ meets a fixed set $Z$ in exactly
one vertex, and every vertex in $Z$ has degree at most two. With $8/7$
in place of $4/3$, we can also require that the Berge girth tend to
infinity, that $\Delta(H)=n^{o(1)}$, and that every subhypergraph
with at most $n^{1-o(1)}$ edges be $1$-degenerate. The construction
extends to every odd uniformity $k\ge3$.

\end{abstract}
\maketitle

\section{Introduction}

For a $k$-uniform hypergraph $H$, let $R_k(H)$ denote the least $N$
such that every red--blue coloring of the $k$-subsets of an $N$-element
set contains a monochromatic copy of $H$. Copies need not be induced.
We call $H$ \emph{$d$-degenerate} if in every nonempty family of its
edges some vertex has degree between $1$ and $d$ in that family. The
least such $d$ is the \emph{degeneracy} of $H$.

For graphs, the Burr--Erd\H{o}s conjecture~\cite{burr}, proved by Lee~\cite{lee},
asserts that $R_2(H)=O_d(n)$ for every $d$-degenerate graph $H$ on $n$
vertices. Fox, Sankar, Simkin, Tidor and Zhou~\cite{fox} obtained a
linear bound for hypergraphs of fixed uniformity and bounded
\emph{skeletal degeneracy}, that is, bounded degeneracy of the graph
whose edges are the pairs lying in a common hyperedge. The situation
is quite different if one bounds the degeneracy of the hypergraph itself.

For every sufficiently large fixed $d$, Kostochka and R\"odl~\cite{kr}
constructed $d$-degenerate triple systems $H$ on $n$ vertices with
$R_3(H)>n^{d^{1/4}}$. Dubroff, Gir\~ao, Hurley and Yap~\cite{dubroff}
obtained a lower bound of order $n^{3/2}$ for $8$-degenerate triple
systems. Even for $d=1$ the Ramsey number need not be linear:
Allen, Boyadzhiyska and Pavez-Sign\'e~\cite{allen} gave
examples with $R_3(H)=\Omega(n^{3/2}/\log n)$.

In the discussion following Problem~5.5 of~\cite{dubroff}, Dubroff,
Gir\~ao, Hurley and Yap suggested that there might be a function $f$
such that $R_3(H)\le n^{f(d)}$ for every $d$-degenerate triple system
on $n$ vertices. This fails already for $d=2$, even if $H$ is
\emph{linear}, that is, any two distinct edges meet in at most one
vertex. All logarithms are to base two.

\begin{theorem}\label{thm:triples}
There is an absolute constant $c>0$ such that for every sufficiently
large $n$ there exists a linear triple system $H$ on $n$ vertices,
without isolated vertices and of degeneracy exactly two, for which
\begin{equation}\label{eq:headline}
       R_3(H)\ge 2^{c(\log n)^{4/3}}
                                      =n^{c(\log n)^{1/3}}.
\end{equation}
\end{theorem}

Problem~5.5 of~\cite{dubroff} asks whether a superpolynomial lower
bound is possible for $1$-degenerate triple systems. Our construction
does not settle this question.

The triple systems in Theorem~\ref{thm:triples} have an \emph{exact
transversal}, a set $Z$ meeting each edge in exactly one vertex, with
$d_H(z)\le2$ for all $z\in Z$. Split each vertex of degree two in $Z$
into two vertices, one for each incident edge. The resulting triple
system is a generalized hedgehog on at most $2n$ vertices, so its
Ramsey number is $O(n^{3/2})$ by Allen, Boyadzhiyska and
Pavez-Sign\'e~\cite{allen}.

The difference can be seen on two edges. If $abz$ and $cdz$ share a
vertex $z\in Z$, linearity implies that $a,b,c,d$ are distinct. Fix
their images in a red--blue coloring, denoting the images by the same
letters. Write $N_R(ab)$ for the unused vertices $x$ for which $abx$
is red. After splitting $z$, a red embedding requires only distinct
representatives of $N_R(ab)$ and $N_R(cd)$. Before splitting, the
image of $z$ must lie in
\[
                         N_R(ab)\cap N_R(cd).
\]
Conlon, Fox and R\"odl~\cite[Theorem~1.2(ii)]{cfr} used a coloring of
pairs with no rainbow triangle in three specified colors to obtain a
three-color Ramsey lower bound for hedgehogs. Here we use a restriction
on triangles to rule out common extensions. In our two-coloring of
triples each pair has many extensions in
both colors, yet every sufficiently large set contains two disjoint
pairs with no common red extension and two with no common blue extension.
Hajebi's lexicographic amplification theorem~\cite[Theorem~1.1]{hajebi} supplies a
directed hypergraph in which every such set contains an arc. We arrange
the positions of each arc in four arrays and use their rows and columns
to produce the two obstructions. We then choose random partitions of
four-element sets into pairs. Joining the two pairs of each partition
to a common new vertex forces every proposed embedding to encounter
an obstruction in the prescribed color.

The construction extends to $k=2\ell-1$ for every $\ell\ge2$.
To state the general result we need an ordering condition. A $k$-uniform
hypergraph is a \emph{relaxed $j$-tree} if its edges can
be ordered $e_1,\ldots,e_m$ so that
\[
      \left|e_i\cap\bigcup_{h<i}e_h\right|\le j
                         \qquad(1\le i\le m).
\]
For a rooted relaxed $j$-tree the root set is included in the union
on the left for every $i$. A triple system is a relaxed $2$-tree if
and only if it is $1$-degenerate. Indeed, reading the order backwards
amounts to deleting at each step an edge containing a vertex of degree
one in the current system.

The \emph{size-Ramsey number} $\Rhat_k(H)$ is the least number of edges
in a $k$-uniform hypergraph $G$ such that every red--blue coloring of
$E(G)$ contains a monochromatic copy of $H$. Fox asked whether all
relaxed $\ell$-trees have polynomial size-Ramsey numbers for fixed
$k$ and $\ell$; see Dudek, La~Fleur, Mubayi and R\"odl~\cite[Question~2.6]{dudek}.
Ji and Ma~\cite{ji} proved
polynomial size-Ramsey bounds for relaxed $\ell$-trees when $k\ge2\ell$
and superpolynomial lower bounds when $\ell+1\le k\le2\ell-2$.
For $k=2\ell-1$ our coloring avoids $H$ but contains every relaxed
$\ell$-tree of the same order in both colors. Nevertheless, all small
subhypergraphs of $H$ are relaxed $2$-trees. Here and below girth
means Berge girth.

\begin{theorem}\label{thm:general}
Fix $\ell\ge2$ and let $k=2\ell-1$. There is a constant $c_\ell>0$
with the following property. If $L=L(n)$ satisfies
\[
          (\log n)^{3/4}=o(L),\qquad L\le (\log n)/100,
\]
then for every sufficiently large $n$ there exists a linear $k$-uniform
hypergraph $H$ on $n$ vertices without isolated vertices, with an exact
transversal $Z$ such that $d_H(z)\le2$ for all $z\in Z$, satisfying
\begin{itemize}
\item[\rm(i)] $R_k(H)\ge 2^{c_\ell L^{4/3}}$;
\item[\rm(ii)] $\Delta(H)\le5\ell\,2^L$ and
  $\girth(H)>\lfloor(\log n)/(4L)\rfloor$;
\item[\rm(iii)] every subhypergraph of $H$ with at most
  $\lfloor n2^{-5L}\rfloor$ edges is a relaxed $2$-tree, whereas
  $H$ is not a relaxed $\ell$-tree.
\end{itemize}
Moreover, in the coloring witnessing \textup{(i)}, every injection of
the roots of a rooted $k$-uniform relaxed $\ell$-tree on at most $n$
vertices extends to a red embedding and to a blue embedding of the tree.
\end{theorem}

For triples, $L=(\log n)/100$ gives Theorem~\ref{thm:triples}.
With a smaller choice of $L$ the girth tends to infinity and the
local ordering condition holds for subhypergraphs with as many as
$n^{1-o(1)}$ edges.

\begin{corollary}\label{cor:local}
For every sufficiently large $n$ there is a linear triple system $H$
on $n$ vertices without isolated vertices such that
\[
   R_3(H)\ge 2^{\Omega((\log n)^{8/7})},
   \qquad \Delta(H)=n^{o(1)},\qquad \girth(H)>25(\log n)^{1/7}.
\]
Every subhypergraph of $H$ with at most
$\lfloor n2^{-(\log n)^{6/7}/20}\rfloor$ edges is $1$-degenerate,
but $H$ is not. The coloring giving the lower bound avoids $H$ and
contains, in each color, every rooted relaxed $2$-tree on at most
$n$ vertices.
\end{corollary}

For comparison, taking $\Delta=\lfloor\log n\rfloor$ in the lower
bound of Fan and Lin~\cite{fan} gives triple systems of maximum degree
at most $\log n$ with superpolynomial Ramsey numbers. Their result
does not require the triple systems to be linear or of bounded degeneracy.

The Ramsey lower bounds in Theorems~\ref{thm:triples} and~\ref{thm:general}
and Corollary~\ref{cor:local} hold also for the size-Ramsey number,
after a possible decrease in the constants in the exponents. Indeed,
for every $k$-uniform hypergraph $H$ without isolated vertices,
\begin{equation}\label{eq:size}
                      \Rhat_k(H)\ge R_k(H)/k.
\end{equation}
If a $k$-uniform hypergraph $G$ has fewer than $R_k(H)/k$ edges, it
has fewer than $R_k(H)$ nonisolated vertices. On these vertices there
is a red--blue coloring of the complete $k$-uniform hypergraph with no
monochromatic copy of $H$. Its restriction to $E(G)$ has the same
property, since every vertex of a copy of $H$ must be nonisolated in $G$.

\section{Pairs of edges and their supports}\label{sec:prelim}

Write $\binom Vr$ for the family of $r$-subsets of a set $V$.
Fix $\ell\ge2$ and set $k=2\ell-1$ and $b=2\ell$. Let
$\cF=(S_i)_{i\in I}$ be a finite indexed family of $b$-subsets of $W$.
For each $i$ choose a partition $S_i=A_i\mathbin{\dot\cup}A'_i$ into
two $\ell$-sets. Replace $S_i$ by the two edges
\begin{equation}\label{eq:pair}
        E_i=A_i\cup\{z_i\}\cup X_i,\qquad
        E'_i=A'_i\cup\{z_i\}\cup Y_i,
        \qquad |X_i|=|Y_i|=\ell-2,
\end{equation}
where all the sets $\{z_i\},X_i,Y_i$, $i\in I$, are mutually disjoint
and disjoint from $W$. Denote the resulting $k$-uniform hypergraph by
$J(\cF)$, taking the union of its edges as its vertex set. We call
$S_i$ the \emph{support} of $E_i,E'_i$. The vertices in $\bigcup_i S_i$
are called old and the others new. The set $\{z_i:i\in I\}$ is an
exact transversal, all of whose vertices have degree two.

A Berge cycle of length $j\ge2$ consists of distinct edges
$F_1,\ldots,F_j$ and distinct vertices $v_1,\ldots,v_j$ with
$v_h\in F_h\cap F_{h+1}$ for $1\le h\le j$, where $F_{j+1}=F_1$.
The girth of a family is the length of a shortest Berge cycle, or
infinity if there is none. In an indexed family distinct edges mean
distinct indices. In particular, two equal supports give a cycle of
length two, as do any two supports sharing at least two vertices.

Call a vertex \emph{repeated} in a family if it belongs to at least
two members. Reading a relaxed $j$-tree order backwards gives a
deletion order in which each edge contains at most $j$ repeated vertices
at the time of deletion, and conversely. Restricting a relaxed $j$-tree
order to any subfamily preserves the defining inequality.

\begin{proposition}\label{prop:structure}
For every choice of the partitions of the supports the following hold.
\begin{itemize}
\item[\rm(a)] $J(\cF)$ is a relaxed $\ell$-tree if and only if every
nonempty subfamily of $\cF$ has a vertex of degree one.
\item[\rm(b)] If every nonempty subfamily of $\cF$ has a member
containing at most two vertices repeated in that subfamily, then
$J(\cF)$ is a relaxed $2$-tree.
\item[\rm(c)] $\girth(J(\cF))\ge\girth(\cF)$.
\end{itemize}
\end{proposition}

\begin{proof}
For (a), suppose that every nonempty subfamily has a vertex of degree
one. Unless $\cF$ is empty, choose such a vertex $v$ in $\cF$, say
$v\in A_i$. In $E_i$
the $\ell-1$ vertices of $\{v\}\cup X_i$ all have degree one, so at
most $\ell$ vertices are repeated. Delete $E_i$. Now $z_i$ has degree
one and the same argument, with $\{z_i\}\cup Y_i$, permits the deletion
of $E'_i$. Repeating this procedure on the remaining supports proves
sufficiency.

Conversely, let $\cF'$ be a nonempty subfamily with no vertex of degree
one. In $J(\cF')$ each edge contains $\ell$ repeated old vertices as
well as the repeated vertex $z_i$ of its support. No edge can be deleted
first. Hence neither $J(\cF')$ nor $J(\cF)$ is a relaxed $\ell$-tree.

For (b), choose $S_i$ with at most two repeated vertices. One of its
halves, say $A_i$, contains at most one of them. Counting $z_i$, we
obtain at most two repeated vertices in $E_i$. After deleting $E_i$,
only the old vertices of $E'_i$ can be repeated, so we may delete
$E'_i$ as well. The hypothesis passes to the remaining family.

For (c), a Berge cycle of length $j$ gives a cycle of length $2j$ in
the bipartite incidence graph of $J(\cF)$. Delete the leaves belonging
to the sets $X_i,Y_i$ and contract each path $E_i,z_i,E'_i$ to a
single vertex $S_i$. The resulting graph is the incidence graph of
$\cF$, with unused vertices of $W$ omitted. Each incidence of an old
vertex with $S_i$ comes from exactly one incidence with $E_i$ or $E'_i$,
since $A_i$ and $A'_i$ are disjoint. Thus no two uncontracted edges of
the cycle are identified. The contracted paths are disjoint, so they
cannot contain the whole cycle. Its image is therefore a nonempty
closed trail of length at most $2j$. This trail contains a simple cycle,
giving a Berge cycle in $\cF$ of length at most $j$.
\end{proof}

\section{A coloring with incompatible pairs}\label{sec:colouring}

For a red--blue coloring of $\binom Vk$, an $\ell$-set $A$ and a
color $c$, set
\[
 P_c(A)=\{z\in V\setminus A:A\cup\{z\}\subseteq Q
                     \text{ for some $k$-set $Q$ of color $c$}\}.
\]
Two disjoint $\ell$-sets $A,A'$ are \emph{incompatible in $c$} if
$P_c(A)\cap P_c(A')=\varnothing$. In a copy of~\eqref{eq:pair} of
color $c$, the image of $z_i$ must belong to both extension sets.
Thus the images of the two halves of $S_i$ cannot be incompatible in $c$.

An $r$-digraph is a collection of ordered $r$-tuples of distinct
vertices, called arcs. We use the following consequence of the
lexicographic amplification theorem of Hajebi~\cite[Theorem~1.1]{hajebi}.

\begin{lemma}\label{lem:amplify}
For fixed $r\ge3$ and every sufficiently large integer $s$ there is
an $r$-digraph $\cD$ on $N_0$ vertices such that
\[
          \log N_0=\Theta_r\bigl((\log s)^{4/3}\bigr)
\]
and every $s$-set contains an arc. For any choice of at most three
arcs, the vertices of their union can be represented by distinct words
of a common length over $[r]=\{1,\ldots,r\}$ as follows. For each chosen arc
$(v_1,\ldots,v_r)$, at the first coordinate where its words are not
all equal, the letter of $v_i$ is $i$ for every $i$.
\end{lemma}

\begin{proof}
Take $h=3$ in \cite[Theorem~1.1]{hajebi}. For a positive integer $a$,
the condition $\log s\ge C_r(a+1)^3$ suffices to give a
$3$-lexicographic $r$-digraph of order $s^a$ and independence number
less than $s$, where $C_r$ depends only on $r$. Choosing
$a=\lfloor\gamma_r(\log s)^{1/3}\rfloor$ with $\gamma_r>0$ sufficiently
small gives
\[
          \log N_0=a\log s=\Theta_r\bigl((\log s)^{4/3}\bigr).
\]
By definition, every subdigraph with at most three arcs embeds in a
lexicographic power of a single arc. The words are the images of its
vertices under such an embedding.
\end{proof}

The two properties of $\cD$ play different roles. Its independence
number ensures that every $s$-set contains an arc. The representation
of three arcs will control the labels on the three pairs of a triangle,
even when the pairs come from different arcs. For a related labeling
of pairs by their positions in an arc, see the proof of
Theorem~2.7 in~\cite{hajebi}.

\begin{lemma}\label{lem:colouring}
Let $r=4\ell^2$. For every sufficiently large integer $s$ there is a
red--blue coloring of $\binom Vk$ with
$\log N=\Theta_\ell((\log s)^{4/3})$, where $N=|V|$, such that
\begin{itemize}
\item[\rm(a)] for each color $c$, every $s$-subset of $V$ contains
two $\ell$-sets incompatible in $c$;
\item[\rm(b)] in each color every rooted relaxed $\ell$-tree on at most
$\lfloor N/(100rs)\rfloor$ vertices embeds with any prescribed injection
of its roots.
\end{itemize}
\end{lemma}

\begin{proof}
Let $V_0$ be the vertex set of the digraph $\cD$ in
Lemma~\ref{lem:amplify}. We first color $\binom{V_0}k$. Arrange the
$r$ positions of an arc in four $\ell\times\ell$ arrays, two of type
$R$ and two of type $B$, using the same arrangement for every arc.
Label a pair of positions in an array of type $C$ by $C_0$ if they
lie in the same row and by $C_1$ otherwise. Label a pair from different
arrays by $*$. Each arc assigns these labels to its pairs of vertices.
Pairs in no arc remain unlabeled.

If two vertices occur together in two arcs, represent the arcs
simultaneously by words. In either arc the first coordinate at which
the two words differ is the first coordinate at which the arc splits,
since all $r$ letters there are distinct. The two letters specify the
positions of the vertices in both arcs. In particular the label does
not depend on the arc. Moreover,
\begin{equation}\label{eq:triangle}
       \text{\emph{Every fully labeled triangle has at most two distinct labels.}}
\end{equation}
Indeed, choose an arc for each pair and represent these at most three
arcs simultaneously. At the first coordinate at which the three words
are not all equal, suppose first that two letters coincide. The two
pairs involving the third word then have the same label. If all three
letters are distinct, the labels are those of the three corresponding
positions. Within one array only $C_0,C_1$ occur. If the positions lie
in more than one array, at least two of the pairs have label $*$.
This proves~\eqref{eq:triangle}.

Call an $\ell$-set a \emph{$C_i$-mark} if all its pairs have label
$C_i$, and refer to marks of either index as \emph{$C$-marks}. Thus
each row of a $C$-array is a $C_0$-mark and each column a $C_1$-mark.
Color a $k$-set $Q$ red if it contains no $R$-mark, and blue if it
contains an $R$-mark but no $B$-mark. If $Q$ contains both an
$R_i$-mark and a $B_j$-mark, color it red for $i=j$ and blue for
$i\ne j$.

An $R$-mark and a $B$-mark in $Q$ meet in exactly one vertex: they
cannot share a pair, and $2\ell>|Q|$. Fixing a $B$-mark $U$, we see
that each $R$-mark is $(Q\setminus U)\cup\{u\}$ for some $u\in U$.
If marks of both indices occurred, their two distinct vertices in $U$,
together with any vertex of $Q\setminus U$, would give a triangle with
labels $R_0,R_1$ and a $B$-label. This contradicts~\eqref{eq:triangle}.
Interchanging $R$ and $B$ proves uniqueness of the other index as well.
The coloring is therefore well defined.

In a fixed arc take a row $A_0$ of the first $R$-array and a column
$A_1$ of the second. These are disjoint $R_0$- and $R_1$-marks. Suppose
that $z\in P_{\rm red}(A_0)\cap P_{\rm red}(A_1)$, and let $Q_i$ be a
red $k$-set containing $A_i\cup\{z\}$ for $i=0,1$. Since $Q_i$ is red
and contains an $R_i$-mark, it must contain a $B_i$-mark. This mark
meets $A_i$ in a single vertex $u_i$
and contains all of $Q_i\setminus A_i$, in particular $z$. Thus
$zu_0,zu_1$ have labels $B_0,B_1$, whereas $u_0u_1$ has label $*$
since its ends lie in different arrays. This contradicts~\eqref{eq:triangle}.
For blue take a row of the first $B$-array and a column of the second.
A blue $k$-set containing a $B_i$-mark must contain an $R_{1-i}$-mark,
so a common blue extension would give the three labels $R_1,R_0,*$.
Every $s$-set contains an arc, proving (a) on $V_0$.

Restriction to a subset can only shrink the sets $P_c(A)$. We may
therefore discard vertices to obtain (b) without losing (a). Set
\[
          p=\left\lfloor\frac{N_0}{50rs}\right\rfloor,
          \qquad m=(\ell^2-1)(p-1).
\]
An array is retained as long as all its vertices remain, even if the
rest of its arc has been deleted. Delete a vertex $x$ if, for some
type $C$, no $p$ retained $C$-arrays through $x$ are pairwise disjoint
outside $x$. Assign $x$ one such type $C$. From a maximal
family of these arrays pairwise disjoint outside $x$, form $Z_x$ by
taking their union and omitting $x$. Then $|Z_x|\le m$ and every
retained $C$-array through $x$ meets $Z_x$.

When no further deletion is possible, consider separately the vertices
assigned to each type $C$. Color them in reverse order of deletion
with $m+1$ auxiliary colors, avoiding at $x$ the colors already used
on $Z_x$. No color class contains a $C$-array. Otherwise, at the
deletion of its first vertex $x$, that array was still present and met
$Z_x$ at some vertex $y$. Since $y$ was colored before $x$, their
colors differ. Each class consequently has fewer than $s$ vertices,
as every $s$-set contains an arc and hence a $C$-array. The number of
deleted vertices is therefore less than
\[
               2s(m+1)\le2s\ell^2p\le N_0/100.
\]
Let $V$ consist of the remaining vertices. In particular $N=|V|\ge N_0/2$,
and each $x\in V$ lies in $p$ arrays of each type pairwise disjoint
outside $x$.

We claim that if $A\in\binom V\ell$, $F\subseteq V\setminus A$ and
$|F|+\ell<p$, then in either prescribed color there is a $k$-set
containing $A$ and avoiding $F$. Fix $x\in A$. For red, take a $B$-array
through $x$ avoiding $F\cup(A\setminus\{x\})$. Such an array exists
since each forbidden vertex excludes at most one of the $p$ arrays.
Let $U_0,U_1$ be its row and column through $x$. Then $U_i$ is a
$B_i$-mark and $A\cap U_i=\{x\}$, so $|A\cup U_i|=k$.

If both sets were blue, $A\cup U_i$ would contain an $R_{1-i}$-mark
of the form $(A\setminus\{x\})\cup\{u_i\}$ with $u_i\in U_i$. We
have $u_0\ne u_1$, since otherwise the same set would be marked with
both indices. For $y\in A\setminus\{x\}$ the triangle $yu_0u_1$ has
labels $R_1,R_0$ and a $B$-label, contrary to~\eqref{eq:triangle}.
Thus one set is red. For blue take an $R$-array. If both sets were red,
the corresponding $B_0$- and $B_1$-marks would yield a triangle with
labels $B_0,B_1$ and an $R$-label. This proves the claim.

Finally, let $T$ be as in (b) and fix the images of its roots. For
large $s$ we have $|V(T)|\le\lfloor N/(100rs)\rfloor<p$. Follow a
relaxed $\ell$-tree order. At the next edge $e$ at most $\ell$ vertices
already have images. Choose an $\ell$-subset of $e$ containing them
and assign unused images to its as yet unmapped vertices. Let $A$ be
the set of these $\ell$ images and $F$ the set of all other images used
so far. Since $|F|+\ell\le|V(T)|<p$, the claim gives a set $Q$ of
the prescribed color containing $A$ and avoiding $F$. Map the remaining
vertices of $e$ bijectively onto $Q\setminus A$. This extends the
embedding at each step. Isolated nonroots may be placed last.
\end{proof}

\section{The choice of the supports}\label{sec:sampling}

Let $n$ and $L$ be as in Theorem~\ref{thm:general}. Recall that
$b=2\ell$, $k=b-1$ and $r=4\ell^2$. Set
\begin{equation}\label{eq:params}
\begin{aligned}
 s&=\left\lfloor 2^{L/(b+1)}\right\rfloor, & D&=s^{b+1},
 &t&=\left\lfloor\frac{n}{4kD}\right\rfloor,\\
 M&=tD, &g&=\left\lfloor\frac{\log n}{4L}\right\rfloor,
 &q_0&=\left\lfloor\frac{t}{D^3}\right\rfloor.
\end{aligned}
\end{equation}
For sufficiently large $n$,
\[
       D\le2^L\le n^{1/100},\qquad t\ge\frac{n}{8kD},
       \qquad b\le s<t,\qquad g\ge25.
\]
Fix the coloring on $V$ given by Lemma~\ref{lem:colouring} for this
value of $s$, and write $N=|V|$. Since $\log s=\Theta_\ell(L)$ and
$(\log n)^{3/4}=o(L)$, we have
\begin{equation}\label{eq:scales}
       \log N=\Theta_\ell(L^{4/3}),\qquad
       \log n=o(\log N),\qquad \log N=o(s).
\end{equation}
In particular $N/(100rs)>n$ for large $n$.

\begin{lemma}\label{lem:sample}
On a set $W$ of $t$ vertices there is a family $\cF=(S_i)_{i\in I}$
of $b$-sets with partitions $S_i=A_i\mathbin{\dot\cup} A'_i$ into two
$\ell$-sets such that the following hold.
\begin{itemize}
\item[\rm(a)] For each injection $f:W\to V$ and each color $c$ there
is an $i$ such that $f(A_i)$ and $f(A'_i)$ are incompatible in $c$.
\item[\rm(b)] Any $q$ members of $\cF$, $1\le q\le q_0$, have union
of size greater than $(b-3/2)q$.
\item[\rm(c)] $M-\sqrt n\le |\cF|\le M$, $\Delta(\cF)\le2bD$ and
$\girth(\cF)>g$.
\end{itemize}
\end{lemma}

\begin{proof}
In each of $M$ independent trials choose an unordered pair $\{A_i,A'_i\}$
of disjoint $\ell$-subsets of $W$ uniformly at random. Their unions
$S_i$ are independent uniform $b$-subsets of $W$. We retain repeated
supports until we remove short cycles.

Fix an injection $f:W\to V$ and a color $c$. Call a partition good
for $(f,c)$ if the images of its two parts are incompatible in $c$.
For each $s$-set $U\subseteq W$, apply Lemma~\ref{lem:colouring}(a)
to $f(U)$ and take inverse images. It follows that $U$ contains the
support of at least one good partition. Each partition is counted by
exactly $\binom{t-b}{s-b}$ such $s$-sets, and each support has
$p_b=\tfrac12\binom b\ell$ partitions. The probability that a given
trial is good is therefore at least
\[
       \frac{\binom ts}{\binom{t-b}{s-b}\,p_b\binom tb}
                   =\frac{1}{p_b\binom sb}.
\]
Since $M=ts^{b+1}$, the expected number of good indices is at least
$ts/p_b$. By the Chernoff bound and a union bound, the probability
that some $(f,c)$ has fewer than $ts/(2p_b)$ good indices is at most
\[
               2N^t\exp\left(-\frac{ts}{8p_b}\right)=o(1),
\]
where the last equality follows from $\log N=o(s)$.

To prove (b), let $a=b-3/2$, fix $1\le q\le q_0$, and set
$u=\lfloor aq\rfloor$. If $q$ supports have union of size at most
$aq$, they are all contained in some $u$-set. For a fixed $u$-set
the probability that it contains a given support is
$\binom ub/\binom tb\le(u/t)^b$. Hence the probability of such a
choice of $q$ indices is at most
\begin{align*}
 \binom Mq\binom tu\left(\frac ut\right)^{bq}
 &\le\left[\frac{eDt}{q}\left(\frac{et}{aq}\right)^a
                              \left(\frac{aq}{t}\right)^b\right]^q\\
 &\le\left[C_bD\left(\frac qt\right)^{1/2}\right]^q
 \le\left(C_bD^{-1/2}\right)^q,
\end{align*}
where $C_b$ depends only on $b$. Indeed, $(et/x)^x$ increases for
$0<x<t$, $aq\le at/D^3<t$, and $b-a-1=1/2$. As $D\to\infty$,
the sum of the last bounds over $1\le q\le q_0$ is $o(1)$.

Each degree is binomial with mean $Mb/t=bD$. Since $D/\log n\to\infty$,
the probability that any degree exceeds $2bD$ is at most
$t\exp(-bD/3)=o(1)$.

For a Berge cycle of length $j\ge2$, choose in order its $j$ distinct
indices and its $j$ distinct connecting vertices. Each selected support
must contain two prescribed vertices. By independence the expected
number of such cycles is at most
\[
        M^jt^j\left(\frac{b(b-1)}{t(t-1)}\right)^j\le(2b^2D)^j.
\]
The expected number of cycles of length at most $g$ is consequently
at most
\[
               g(2b^2D)^g\le n^{1/4+o(1)},
\]
since $gL\le(\log n)/4$ and $g=o(\log n)$. By Markov's inequality,
with probability $1-o(1)$ there are at most $\sqrt n$ such cycles.

Fix a choice satisfying all the preceding bounds. Mark one index of
each cycle of length at most $g$ and delete all marked indices. This
removes at most $\sqrt n$ supports, destroys all short cycles, including
those arising from repetitions, and preserves (b) and the degree bound.
For every $(f,c)$ at least
\[
     \frac{ts}{2p_b}-\sqrt n
          \ge \frac{n^{99/100}}{16kp_b}-\sqrt n>0
\]
good indices remain, by $t\ge n/(8kD)$ and $D\le n^{1/100}$.
The remaining family therefore satisfies (a)--(c).
\end{proof}

\newpage
\section{Proofs of the main results}\label{sec:proof}

\begin{proof}[Proof of Theorem~\ref{thm:general}]
Let $\cF$ be the family of Lemma~\ref{lem:sample}, with the partitions
given there, and form $J=J(\cF)$ as in~\eqref{eq:pair}. We first show
that the coloring of $\binom Vk$ contains no monochromatic copy of $J$.
If $\varphi$ were an embedding in color $c$, its restriction to the
old vertices $W'=\bigcup_i S_i$ could be extended to an injection
$f:W\to V$, since $|W|=t\le N$. By Lemma~\ref{lem:sample}(a) there
is an index $i$ for which $f(A_i)$ and $f(A'_i)$ are incompatible in
$c$. On the other hand, the two edges $\varphi(E_i),\varphi(E'_i)$ give
\[
           \varphi(z_i)\in P_c(f(A_i))\cap P_c(f(A'_i)),
\]
a contradiction.

Let $\cG\subseteq J$ with $1\le |E(\cG)|\le\lfloor n2^{-5L}\rfloor$.
Let $\cF'$ consist of the supports
for which at least one of the two corresponding edges belongs to
$\cG$. Since $D\le2^L$ and $2^L\ge8k$ for large $n$, we have
\[
          \frac{t}{D^3}\ge\frac{n}{8kD^4}\ge n2^{-5L}.
\]
Thus $|\cF'|\le|E(\cG)|\le q_0$. Take any $q\ge1$ members of $\cF'$
and let $v$ be the size of their union. Write $d_x$ for the degree of
$x$ among these $q$ supports. Lemma~\ref{lem:sample}(b) gives
\[
       \sum_{x:\,d_x\ge2}d_x
       \le 2\sum_{x:\,d_x\ge2}(d_x-1)
       =2(bq-v)<3q.
\]
The left hand side counts the incidences of the $q$ supports with
their repeated vertices. Some support therefore contains at most two
such vertices. Proposition~\ref{prop:structure}(b) gives a relaxed
$2$-tree order of $J(\cF')$, which restricts to the desired order of
$\cG$.

In contrast, $J$ is not a relaxed $\ell$-tree. Indeed, if it were,
Proposition~\ref{prop:structure}(a) would allow us to delete the supports
one by one, each time choosing a support with a vertex of degree one
in the current family. This vertex occurs in no later support, so the
chosen vertices would all be distinct. This is impossible, since
\[
                 |\cF|\ge tD-\sqrt n>t=|W|
\]
for large $n$, by $t\ge n/(8kD)$ and $D\to\infty$.

By Proposition~\ref{prop:structure}(c), $\girth(J)\ge\girth(\cF)>g$.
In particular $J$ is linear. An old vertex occurs in exactly one edge
of each support containing it, and a new vertex has degree at most two.
Thus $\Delta(J)\le2bD$. Each support contributes $2\ell-3$ new vertices,
so by~\eqref{eq:params}
\[
       |V(J)|=|W'|+(2\ell-3)|\cF|
       \le t+(2\ell-3)M\le\frac{(2\ell-2)n}{4k}<\frac n2.
\]

Choose $u\in\{0,\ldots,k-1\}$ so that
\[
                   n-|V(J)|-u(k-1)\equiv0\pmod k.
\]
This is possible since $k-1\equiv-1\pmod k$, and the left hand side
is positive for large $n$. Add $u$ edges through a fixed vertex of
$W'$, using $k-1$ fresh vertices for each. Partition the remaining
new vertices into disjoint edges of size $k$. The resulting hypergraph
$H$ has exactly $n$ vertices and no isolated vertices.

Adjoin one fresh vertex from each added edge to $\{z_i:i\in I\}$.
This gives the required exact transversal. Each added edge contains at
most one repeated vertex, so it lies on no Berge cycle. The new edges
can be put last, in any order, in each of the local orderings above.
Since $J\subseteq H$, the failure of a relaxed $\ell$-tree order persists.
Also
\[
                    \Delta(H)\le2bD+k-1\le5\ell\,2^L.
\]

Since the coloring of $\binom Vk$ avoids $J$, it also avoids $H$.
By~\eqref{eq:scales}, for some $c_\ell>0$ and all sufficiently large $n$,
\[
                   R_k(H)>N\ge 2^{c_\ell L^{4/3}}.
\]
Finally $N/(100rs)>n$, so Lemma~\ref{lem:colouring}(b) gives the
assertion concerning prescribed roots.
\end{proof}

\begin{samepage}
\begin{proof}[Proof of Theorem~\ref{thm:triples}]
Take $\ell=2$ and $L=(\log n)/100$ in Theorem~\ref{thm:general}.
Every nonempty family of edges meets the exact transversal in a vertex
of positive degree at most two in that family. Thus $H$ is
$2$-degenerate. Since a $1$-degenerate triple system is a relaxed
$2$-tree, part~\textup{(iii)} shows that the degeneracy is exactly two.
Part~\textup{(i)} gives~\eqref{eq:headline} with $c=c_2/100^{4/3}$.
\end{proof}
\end{samepage}

\begin{samepage}
\begin{proof}[Proof of Corollary~\ref{cor:local}]
Set $\ell=2$ and $L=(\log n)^{6/7}/100$. Then
\[
    L^{4/3}=\frac{(\log n)^{8/7}}{100^{4/3}},\qquad
    \frac{\log n}{4L}=25(\log n)^{1/7},\qquad
    5L=\frac{(\log n)^{6/7}}{20}.
\]
Since $2^L=n^{o(1)}$ and a finite girth is an integer, the bounds on
the degree and girth follow from Theorem~\ref{thm:general}(ii).
The remaining assertions follow from the same theorem and the equivalence
of $1$-degeneracy and the relaxed $2$-tree condition for triples.
\end{proof}
\end{samepage}

\section*{Acknowledgments}
The author was partially supported by the Tianjin Municipal Education
Commission Scientific Research Program Project (No.~2025KJ133).

\section*{Declaration of generative AI use}
The author used generative AI to revise the English, organize the exposition,
and identify steps in the proofs that required further justification.
The author takes full responsibility for the content of the article.

\end{document}